\documentclass[11pt,a4paper]{amsart}
\usepackage[T1]{fontenc}
\usepackage{lmodern}
\usepackage[margin=30mm]{geometry}
\usepackage{amsmath,amssymb,mathtools}
\usepackage{microtype,xcolor}
\usepackage[colorlinks=true,linkcolor=blue!45!black,citecolor=blue!45!black,urlcolor=blue!45!black]{hyperref}
\hypersetup{pdftitle={Hölder estimates for complex Monge--Ampère potentials},pdfauthor={Yuxuan Hu}}
\allowdisplaybreaks[2]
\DeclareMathOperator{\PSH}{PSH}
\DeclareMathOperator{\tr}{tr}
\DeclareMathOperator{\Ric}{Ric}
\newcommand{\norm}[1]{\lVert #1\rVert}

\numberwithin{equation}{section}
\newtheorem{theorem}{Theorem}[section]

\newtheorem{corollary}[theorem]{Corollary}
\newtheorem{lemma}[theorem]{Lemma}

\title[Hölder estimates for Monge--Ampère potentials]{Hölder estimates for complex Monge--Ampère equations with $L^p$ densities on Kähler manifolds}
\author{Yuxuan Hu}
\author{Bin Zhou}

\address{Yuxuan Hu: School of Mathematical Sciences, Peking University, Beijing 100871, China.} 
\email{huyx@pku.edu.cn}

\address{Bin Zhou: School of Mathematical Sciences, Peking University, Beijing 100871, China.} 
\email{bzhou@pku.edu.cn}

\date{}

\thanks{This work was partially supported by the National Key R\&D Program of China (Grant No.~2023YFA009900) and the National Natural Science Foundation of China (Grant No.~12271008).}

\begin{document}
\begin{abstract}
We show that $\frac{2}{np^*}$ is the supremum of the exponents for which a uniform global Hölder estimate holds for solutions of the complex Monge--Ampère equation with $L^p$ density on compact Kähler manifolds of complex dimension $n\geq 2$, where $p>1$ and $p^*=\frac{p}{p-1}$. To prove the estimate, we approximate the potential by the twisted Kähler--Ricci flow and combine a short-time trace estimate with spatial interpolation.
\end{abstract}
\maketitle

\section{Introduction}

Let $(X,g)$ be a connected compact Kähler manifold of complex dimension
$n\geq 2$. We normalize its Kähler form $\omega$ by $\int_X\omega^n=1$
and use the convention $dd^c=\sqrt{-1}\,\partial\bar\partial$.
Let $\PSH(X,\omega)$ denote the space of $\omega$-plurisubharmonic functions
on $X$. For $u\in\PSH(X,\omega)$, set $\omega_u=\omega+dd^c u$. When $u$ is
smooth and $\omega_u>0$, let $g_u$ be the corresponding metric.

Fix $p>1$ and set $p^*=\frac{p}{p-1}$. We take all $L^r$ norms with
respect to $\omega^n$. For $f\geq 0$ with $\int_X f\,\omega^n=1$,
we consider the complex Monge--Ampère equation
\begin{equation}\label{eq:main}
  \omega_\varphi^n=f\omega^n,\qquad
  \varphi\in\PSH(X,\omega)\cap L^\infty(X),\qquad
  \int_X\varphi\,\omega^n=0.
\end{equation}

For smooth $f>0$, Yau~\cite{Yau} proved that \eqref{eq:main} has a unique
smooth solution. For bounded potentials, the measure $\omega_\varphi^n$
is defined in the sense of Bedford and Taylor~\cite{BT}.
Ko{\l}odziej~\cite{Kol} proved existence and uniqueness for densities
in a class of Orlicz spaces. In particular, if $f\in L^p(X,\omega^n)$,
the normalized solution is continuous and satisfies
$\norm{\varphi}_\infty\leq C(X,g,n,p,\norm{f}_{L^p})$.

Ko{\l}odziej~\cite{Kol08} subsequently proved that $\varphi\in C^\alpha(X)$ for some $\alpha>0$ depending on the background manifold. Under the additional assumption of nonnegative orthogonal bisectional curvature, Dinew~\cite{Din10} showed that $\varphi\in C^\alpha(X)$ for every $0<\alpha<\frac{1}{1+np^*}$.

Demailly's regularization of quasi-plurisubharmonic functions by means of the exponential map~\cite{Dem82,Dem94} is widely used in complex pluripotential theory. Demailly et al.~\cite[Theorem~A]{DD+} applied this regularization to show that $\varphi\in C^\alpha(X)$ for every $0<\alpha<\frac{2}{1+np^*}$ on general compact Kähler manifolds.
Ko{\l}odziej and Nguyen~\cite[Section~4]{KN19} adapted this method to prove Hölder continuity on compact Hermitian manifolds for $L^p$ densities bounded away from zero.

In this paper, we approximate $\varphi$ by the smooth time slices of the flow
\begin{equation}\label{eq:flow}
  \partial_t\psi=\log\frac{\omega_{\psi(t)}^n}{\omega^n},\qquad
  \psi(0)=\varphi.
\end{equation}
The forms $\omega_{\psi(t)}$ satisfy the twisted Kähler--Ricci flow
\[
  \partial_t\omega_{\psi(t)}
  =-\Ric(\omega_{\psi(t)})+\Ric(\omega),
\]
where $\Ric$ denotes the Ricci form. This regularization gives the following global Hölder estimate.

\begin{theorem}\label{thm:main}
Let $f\in L^p(X,\omega^n)$ be nonnegative with $\int_X f\,\omega^n=1$,
and let $\varphi$ be the normalized solution of \eqref{eq:main}.
Then for every $0<\alpha<\frac{2}{np^*}$,
\begin{equation}\label{eq:theorem}
  \norm{\varphi}_{C^\alpha(X,g)}
  \leq C\bigl(X,g,n,p,\alpha,\norm{f}_{L^p(X,\omega^n)}\bigr).
\end{equation}
\end{theorem}

After completing this paper, we learned of a talk given by Nicholas McCleerey
at the Fields Institute on November 12, 2026. In that talk, he announced
the estimate in Theorem~\ref{thm:main} and described a proof using a
two-point maximum principle.

The example of Pli\'{s}~\cite{Pl} on the unit ball, in the form given by Guedj, Ko{\l}odziej and Zeriahi~\cite[Example~4.5]{GKZ}, rules out any Hölder exponent above $\frac{2}{np^*}$ and extends to the compact setting~\cite[p.~621]{DD+}. The case of $\alpha=\frac{2}{np^*}$ remains open.

Our use of the flow is inspired by the auxiliary flow argument of Li, Wang and Zheng~\cite[Section~3.4 and Lemma~3.2]{LWZ}. The Hölder estimate follows from bounds on $\psi(t)-\varphi$ and
$\Delta_g\psi(t)$ for small $t$.
Truncating $f$ gives a bounded density whose potential stays close to $\varphi$ by the stability estimate of Dinew and Zhang~\cite{DZ}. We use this potential to construct an upper barrier for the flow. Keeping track of the coefficient of $t\log(1/t)$ in this upper bound gives the required estimate for $n+\Delta_g\psi(t)$. By interpolation, the sum of the $C^\alpha$ norms of $\psi(2^{-j-1}t)-\psi(2^{-j}t)$ is finite for every $0<\alpha<\frac{2}{np^*}$.

The same estimates show that $\psi(t)$ is Hölder continuous up to $t=0$ as a map into $C^\alpha(X,g)$.

\begin{corollary}\label{cor:flow-time}
Under the assumptions of Theorem~\ref{thm:main}, let $\psi$ solve
\eqref{eq:flow} with initial potential $\varphi$. If
\[
  0<\alpha<\frac{2}{np^*},\qquad
  0<\beta<1-\frac{np^*\alpha}{2},
\]
then for every $s\geq0$ and $0<h\leq t_0$,
\[
  \norm{\psi(s+h)-\psi(s)}_{C^\alpha(X,g)}\leq C h^\beta,
\]
where $t_0>0$ depends only on $g$ and $C$ depends only on
$X$, $g$, $n$, $p$, $\alpha$, $\beta$ and an upper bound for $\norm{f}_{L^p}$.
The range of $\beta$ is optimal in the sense that for every $\beta>1-\frac{np^*\alpha}{2}$, the same estimate does not hold.
\end{corollary}

In particular, we see that the smooth potentials $\psi(h)$ converge to
$\varphi$ in $C^\alpha(X,g)$ with error at most $Ch^\beta$.

\section{Proof of Theorem~\ref{thm:main}}

\subsection{Estimates along the flow}
Assume first that $f$ is smooth and strictly positive. Below, $C$ denotes
a constant depending only on $X$, $g$, $n$, $p$, $\alpha$ and an upper
bound for $\norm{f}_{L^p}$. We call such a constant uniform.

For a smooth Kähler potential $u$, we write $\tr_u$ and $\Delta_u$ for
the trace and the complex Laplacian with respect to $g_u$. Thus, in local
holomorphic coordinates,
\[
  \tr_u g=g_u^{i\bar j}g_{i\bar j},\qquad
  \Delta_u h=g_u^{i\bar j}\partial_i\partial_{\bar j}h,\qquad
  \tr_g g_u=n+\Delta_g u,
\]
where repeated indices are summed and the subscript $g$ denotes the
background metric.

For a smooth positive initial density, the flow \eqref{eq:flow} has a unique smooth solution for all $t\geq0$ by~\cite{GZ}.

\begin{lemma}\label{lem:flow-approximation}
For every $0<\eta<1$ and $0<t<\frac{1}{2}$,
\begin{equation}\label{eq:flow-approximation}
  -Ct\log\frac{1}{t}\leq \psi(t)-\varphi
  \leq \frac{n+\eta}{p-1}\,t\log\frac{1}{t}+C_\eta t.
\end{equation}
Here $C$ is uniform, and $C_\eta$ may also depend on $\eta$.
\end{lemma}

\begin{proof}
Set $K=\norm{f}_{L^p}$ and $R_0=(2K^p)^{\frac{1}{p-1}}$.
Choose a smooth nondecreasing function $\chi$ on $[0,\infty)$ such that
$\chi(s)=s$ for $0\leq s\leq 1$ and $0<\chi(s)\leq\min\{s,2\}$ for $s>0$.
For $R>R_0$, set
\[
  h_R=R\chi\!\left(\frac{f}{R}\right),\qquad a_R=\int_X h_R\,\omega^n,\qquad f_R=\frac{h_R}{a_R}.
\]
Since $h_R=f$ on $\{f\leq R\}$ and $h_R\leq f$, we have
\[
  1-a_R\leq\int_{\{f>R\}} f\,\omega^n
  \leq K^pR^{1-p}\leq \frac{1}{2}.
\]
It follows that $a_R\geq \frac{1}{2}$ and
\[
  \norm{f_R}_\infty\leq 4R,\qquad
  \norm{f_R}_{L^p}\leq 2K,\qquad
  \norm{f_R-f}_{L^1}\leq 2(1-a_R)\leq 2K^pR^{1-p}.
\]
Let $\varphi_R$ be the normalized solution of
\[
  \omega_{\varphi_R}^n=f_R\omega^n,\qquad
  \int_X\varphi_R\,\omega^n=0.
\]
Put $w=\varphi_R-\varphi$ and $c=\frac{\sup_X w+\inf_X w}{2}$.
The difference $w-c$ satisfies $\sup_X(w-c)=-\inf_X(w-c)$, so the
stability estimate of Dinew and Zhang~\cite[Corollary~1.2]{DZ}, applied to
$\varphi_R-c$ and $\varphi$, gives
\[
  \sup_X w-\inf_X w=2\norm{w-c}_\infty
  \leq C_\eta\norm{f_R-f}_{L^1}^{\frac{1}{n+\eta}}.
\]
Here $C_\eta$ is independent of $R$, since $\norm{f_R}_{L^p}\leq 2K$.
As $\int_X w\,\omega^n=0$, we have $\inf_X w\leq 0\leq\sup_X w$. Hence
\begin{equation}\label{eq:stability}
  \norm{\varphi_R-\varphi}_\infty
  \leq C_\eta\norm{f_R-f}_{L^1}^{\frac{1}{n+\eta}}
  \leq C_\eta R^{-\frac{p-1}{n+\eta}}.
\end{equation}

The bound on $f_R$ gives a supersolution of the flow. Set
\[
  \psi_R(t,x)=\varphi_R(x)+\norm{\varphi_R-\varphi}_\infty+t\log(4R).
\]
We have $\partial_t\psi_R=\log(4R)\geq\log f_R$ and
$\psi_R(0)\geq\varphi$. Comparison in \eqref{eq:flow} gives
\[
  \psi(t)-\varphi\leq 2\norm{\varphi_R-\varphi}_\infty+t\log(4R)
  \leq 2C_\eta R^{-\frac{p-1}{n+\eta}}+t\log(4R).
\]
Choosing $R=R_0t^{-\frac{n+\eta}{p-1}}$, we obtain
\begin{equation}\label{eq:upper}
  \psi(t)-\varphi
  \leq \frac{n+\eta}{p-1}\,t\log\frac{1}{t}+C_\eta t.
\end{equation}

For the lower bound, set $A=n+\norm{\varphi}_\infty$ and
\[b(t)=(1-t)\varphi+nt\log t-At\] 
for $0<t<\frac{1}{2}$.
Since $\omega_{b(t)}=(1-t)\omega_\varphi+t\omega\geq t\omega$,
\[
  \partial_t b=-\varphi+n\log t+n-A\leq n\log t
  \leq\log\frac{\omega_{b(t)}^n}{\omega^n}.
\]
For $0<\tau<t$, compare $b-\norm{b(\tau)-\psi(\tau)}_\infty$ with
$\psi$ on $[\tau,t]$. Both $b(\tau)$ and $\psi(\tau)$ converge uniformly
to $\varphi$ as $\tau\to0$, so $b(t)\leq\psi(t)$. The uniform
bound on $\norm{\varphi}_\infty$ gives
\begin{equation}\label{eq:approx}
  \psi(t)-\varphi\geq -Ct\log\frac{1}{t}.
\end{equation}
\end{proof}

We next use the upper bound in \eqref{eq:flow-approximation} to estimate the trace of the evolving metric.

\begin{lemma}\label{lem:flow-trace}
There is a $t_0>0$, depending only on $g$, such that for every $\sigma>0$,
\begin{equation}\label{eq:trace}
  \norm{n+\Delta_g\psi(t)}_\infty
  \leq C_\sigma t^{-(np^*-1+\sigma)},\qquad 0<t\leq t_0,
\end{equation}
where $C_\sigma$ may also depend on $\sigma$.
\end{lemma}

\begin{proof}
Write $\psi=\psi(t)$ and set
\[
  U=\partial_t\psi=\log\frac{\omega_\psi^n}{\omega^n},\qquad
  v=n+\Delta_g\psi.
\]
The computation in Yau's second-order estimate (see also~\cite[Lemma~3.4, (3.12)]{LWZ}) gives
\[
  \Delta_\psi\log v
  \geq -\frac{\tr_g\Ric(\omega_\psi)}{v}-C\tr_\psi g.
\]
Since $\Ric(\omega_\psi)=\Ric(\omega)-dd^c U$ and $v\,\tr_\psi g\geq n^2$, we have
\begin{equation}\label{eq:trace-differential}
  \Delta_\psi\log v\geq\frac{\Delta_g U}{v}-C_g\tr_\psi g,
\end{equation}
where $C_g\geq 0$ depends only on $g$. As $\partial_t v=\Delta_g U$,
it follows that 
\[(\partial_t-\Delta_\psi)\log v\leq C_g\tr_\psi g.\]

Set $t_0=\frac{1}{4(C_g+1)}$. For $0<t\leq t_0$, let
\[
  Q=t\log v-\psi+(1-(C_g+1)t)\varphi.
\]
Since $\Delta_\psi\psi=n-\tr_\psi g$ and
$\Delta_\psi\varphi=\tr_\psi g_\varphi-\tr_\psi g$, we have
\begin{align*}
  (\partial_t-\Delta_\psi)Q
  &\leq \log v-U+n-(C_g+1)\varphi
       -(1-(C_g+1)t)\tr_\psi g_\varphi-t\,\tr_\psi g\\
  &\leq \log(ve^{-U})-t\,\tr_\psi g+C.
\end{align*}
Here $1-(C_g+1)t>0$, $\tr_\psi g_\varphi>0$ and $\norm{\varphi}_\infty$ is
uniformly bounded.
If $\lambda_1,\ldots,\lambda_n$ are the eigenvalues of $g_\psi$ with
respect to $g$, then $e^U=\prod_i\lambda_i$ and
\[
  ve^{-U}=\sum_{i=1}^n\prod_{j\ne i}\frac{1}{\lambda_j}
  \leq n\left(\sum_{i=1}^n\frac{1}{\lambda_i}\right)^{n-1}
  =n(\tr_\psi g)^{n-1}.
\]
Applying $(n-1)\log x-x\leq C_n$ with $x=t\,\tr_\psi g$, we obtain
\[
  (\partial_t-\Delta_\psi)Q\leq(n-1)\log\frac{1}{t}+C.
\]
For each smooth initial potential, $v(0)>0$, so $t\log v(t)\to0$
uniformly as $t\to0$. Since $Q(0)=0$, the maximum principle gives
\[
  Q(t)\leq\int_0^t\left[(n-1)\log\frac{1}{s}+C\right]\,ds
  \leq(n-1)t\log\frac{1}{t}+C't.
\]
By \eqref{eq:upper},
\[
  \log v=\frac{Q+\psi-\varphi}{t}+(C_g+1)\varphi
  \leq\left(n-1+\frac{n+\eta}{p-1}\right)\log\frac{1}{t}+C_\eta.
\]
Take $\eta=\min\{\frac{1}{2},(p-1)\sigma\}$. Then
\[
  n-1+\frac{n+\eta}{p-1}
  =np^*-1+\frac{\eta}{p-1}\leq np^*-1+\sigma.
\]
This proves \eqref{eq:trace}.
\end{proof}

\subsection{Interpolation and the Hölder estimate}
To estimate the difference between two time slices, we interpolate its uniform norm with the uniform norm of its Laplacian. We first record the interpolation inequality on $(X,g)$.

\begin{lemma}\label{lem:spatial-interpolation}
Let $0<\alpha<1$. For every smooth real-valued function $h$ on $X$,
\begin{equation}\label{eq:spatial-interpolation}
  \norm{h}_{C^\alpha(X,g)}
  \leq C_\alpha\norm{h}_\infty^{1-\frac{\alpha}{2}}
       \bigl(\norm{h}_\infty+\norm{\Delta_g h}_\infty\bigr)^{\frac{\alpha}{2}},
\end{equation}
where $C_\alpha$ depends only on $(X,g)$ and $\alpha$.
\end{lemma}

\begin{proof}
Put $A=\norm{h}_\infty$ and $B=\norm{\Delta_g h}_\infty$. We may
assume $A>0$. We first show that
\begin{equation}\label{eq:elementary}
  \norm{\nabla h}_\infty\leq C\sqrt{A(A+B)}.
\end{equation}
Choose $0<r_0\leq 1$ smaller than the injectivity radius of $(X,g)$.
For $x\in X$ and $0<r\leq r_0$, identify $T_xX$ isometrically with
$\mathbb{R}^{2n}$ and set
\[
  h_{x,r}(z)=h(\exp_x(rz)),\qquad z\in B_1(0)\subset\mathbb{R}^{2n}.
\]
In these coordinates, $r^2\Delta_g$ is uniformly elliptic and its
coefficients have $C^1$ bounds independent of $x$ and $r$. Take $\ell=4n$.
The interior $W^{2,\ell}$ estimate \cite[Theorem~9.11]{GilTru} and
Sobolev embedding give
\[
  r|\nabla h(x)|_g
  \leq C\norm{h_{x,r}}_{W^{2,\ell}(B_{\frac{1}{2}}(0))}
  \leq C(A+r^2B).
\]
Taking $r=r_0\sqrt{\frac{A}{A+B}}$ gives \eqref{eq:elementary}.

For $x,y\in X$, let $d_g(x,y)$ denote their distance. Then
\begin{align*}
  |h(x)-h(y)|
  &\leq \min\bigl\{2A,\norm{\nabla h}_\infty d_g(x,y)\bigr\}\\
  &\leq (2A)^{1-\alpha}\bigl(\norm{\nabla h}_\infty d_g(x,y)\bigr)^\alpha\\
  &\leq C_\alpha A^{1-\frac{\alpha}{2}}(A+B)^{\frac{\alpha}{2}}d_g(x,y)^\alpha.
\end{align*}
This implies
\[
  [h]_{C^\alpha(X,g)}
  \leq C_\alpha A^{1-\frac{\alpha}{2}}(A+B)^{\frac{\alpha}{2}}.
\]
Hence
\begin{eqnarray*}
  \norm{h}_{C^\alpha(X,g)}
  = A+[h]_{C^\alpha(X,g)}
  &\leq& A^{1-\frac{\alpha}{2}}
     \bigl(A^{\frac{\alpha}{2}}+C_\alpha(A+B)^{\frac{\alpha}{2}}\bigr)\\
  &\leq& (1+C_\alpha)A^{1-\frac{\alpha}{2}}(A+B)^{\frac{\alpha}{2}}.
  \qedhere
\end{eqnarray*}
\end{proof}

\begin{proof}[Completion of the proof of Theorem~\ref{thm:main}]
Fix $0<\alpha<\frac{2}{np^*}$ and take $0<\sigma<\frac{2}{\alpha}-np^*$.
For $j\geq 0$, set $s_j=2^{-j}t_0$.
Lemma~\ref{lem:flow-approximation} gives $\psi(s_j)\to\varphi$ uniformly.
Hence
\begin{equation}\label{eq:dyadic-decomposition}
  \varphi=\psi(s_0)+\sum_{j=0}^\infty\bigl(\psi(s_{j+1})-\psi(s_j)\bigr).
\end{equation}
Using Lemma~\ref{lem:flow-approximation} with $\eta=\frac{1}{2}$ and
Lemma~\ref{lem:flow-trace}, we obtain
\begin{align}
  \norm{\psi(s_{j+1})-\psi(s_j)}_\infty
  &\leq C s_j\log\frac{e}{s_j}\leq C(1+j)2^{-j}, \label{eq:dyadic-size}\\
  \norm{\Delta_g\psi(s_{j+1})-\Delta_g\psi(s_j)}_\infty
  &=\norm{v(s_{j+1})-v(s_j)}_\infty
    \leq C_\sigma 2^{j(np^*-1+\sigma)}. \label{eq:dyadic-laplacian}
\end{align}
Put $\delta=1-\frac{\alpha(np^*+\sigma)}{2}>0$. Substituting
\eqref{eq:dyadic-size} and \eqref{eq:dyadic-laplacian} into
\eqref{eq:spatial-interpolation} gives
\[
  \norm{\psi(s_{j+1})-\psi(s_j)}_{C^\alpha(X,g)}
  \leq C_{\alpha,\sigma}(1+j)^{1-\frac{\alpha}{2}}2^{-j\delta}.
\]
The right-hand side is summable in $j$. At the fixed time $s_0$,
\eqref{eq:flow-approximation} and \eqref{eq:trace} give uniform bounds
for $\norm{\psi(s_0)}_\infty$ and $\norm{\Delta_g\psi(s_0)}_\infty$.
Applying \eqref{eq:spatial-interpolation} to $\psi(s_0)$ and summing
in \eqref{eq:dyadic-decomposition} proves \eqref{eq:theorem} for smooth $f>0$.

For general $f\in L^p(X,\omega^n)$, let $f_\varepsilon=e^{\varepsilon\Delta_g}f$.
These functions are smooth, and the heat semigroup gives
\[
  f_\varepsilon>0,\qquad \int_X f_\varepsilon\,\omega^n=1,\qquad
  \norm{f_\varepsilon}_{L^p}\leq\norm{f}_{L^p},\qquad
  \norm{f_\varepsilon-f}_{L^1}\longrightarrow0
\]
as $\varepsilon\to0$. Let $\varphi_\varepsilon$ be the normalized
solution of \eqref{eq:main} with density $f_\varepsilon$.
By the same stability estimate as in \eqref{eq:stability},
$\varphi_\varepsilon\to\varphi$ uniformly. For any $x,y\in X$,
\[
  |\varphi(x)-\varphi(y)|
  =\lim_{\varepsilon\to0}
    |\varphi_\varepsilon(x)-\varphi_\varepsilon(y)|
  \leq C_\alpha d_g(x,y)^\alpha.
\]
Together with the uniform bound on $\norm{\varphi}_\infty$, this proves \eqref{eq:theorem}.
\end{proof}

\begin{proof}[Proof of Corollary~\ref{cor:flow-time}]
Assume first that $f$ is smooth and positive. For $0<h\leq t_0$ set
$r_j=2^{-j}h$. Choose $\sigma>0$ so that
$\delta=1-\frac{\alpha}{2}(np^*+\sigma)>\beta$.
Applying Lemmas~\ref{lem:flow-approximation}, \ref{lem:flow-trace}
and~\ref{lem:spatial-interpolation} at $r_j$ and $r_{j+1}$ as above gives
\[
  \norm{\psi(r_{j+1})-\psi(r_j)}_{C^\alpha(X,g)}
  \leq C r_j^\delta
  \left(\log\frac{e}{r_j}\right)^{1-\frac{\alpha}{2}}
  \leq C r_j^\beta .
\]
Summing in $j$ and using $\psi(r_j)\to\varphi$ uniformly gives the
estimate at $s=0$.

To obtain a constant independent of $s$, write $U=\partial_t\psi$ and
$f_t=e^U$. Since $\partial_t U=\Delta_\psi U$ and
$\omega_\psi^n=e^U\omega^n$, integration by parts gives
\begin{align*}
  \frac{d}{dt}\int_X f_t^p\,\omega^n
  &= p\int_X e^{(p-1)U}\Delta_\psi U\,\omega_\psi^n\\
  &=-p(p-1)\int_X e^{(p-1)U}
        |\partial U|_{g_\psi}^2\,\omega_\psi^n\leq0.
\end{align*}
Thus $\norm{f_s}_{L^p}\leq\norm{f}_{L^p}$. Apply the initial-time
estimate to $t\mapsto\psi(s+t)-\int_X\psi(s)\,\omega^n$, which solves
the same equation with normalized initial potential and density $f_s$.

For general $f\in L^p$, take the smooth initial potentials
$\varphi_\varepsilon$ constructed in the proof of Theorem~\ref{thm:main}.
The parabolic comparison principle bounds the uniform distance between
two approximating flows at any time by the uniform distance between
their initial potentials. Hence these flows converge uniformly to the
flow with initial potential $\varphi$ (see~\cite{GZ}). The estimate
passes to the limit by lower semicontinuity of the $C^\alpha$ norm
under uniform convergence.

For sharpness, set $\gamma_*=\frac{2}{np^*}$ and suppose that the estimate
at $s=0$ holds uniformly for some $\beta>1-\frac{\alpha}{\gamma_*}$.
We show that this would give a uniform spatial Hölder estimate with
exponent greater than $\gamma_*$. For smooth positive initial densities,
put $h_t=\psi(t)-\psi(t/2)$ and $b=np^*-1+\sigma$, where $\sigma>0$.
The assumed estimate and Lemma~\ref{lem:flow-trace} give
\[
  \norm{h_t}_{C^\alpha}\leq Ct^\beta,\qquad
  \norm{\Delta_g h_t}_\infty\leq C_\sigma t^{-b}.
\]
Apply the rescaled interior estimate used in the proof of
Lemma~\ref{lem:spatial-interpolation} to $h_t-h_t(x)$ on $B_r(x)$.
Since $|h_t-h_t(x)|\leq Ct^\beta r^\alpha$ there, we obtain
\[
  |\nabla h_t(x)|\leq C_\sigma\bigl(r^{\alpha-1}t^\beta+r t^{-b}\bigr).
\]
Take $r=t^{\frac{\beta+b}{2-\alpha}}$ for small $t$. For
$\alpha<\gamma<1$, bound $|h_t(x)-h_t(y)|$ by
$Ct^\beta d_g(x,y)^\alpha$ when $d_g(x,y)\geq r$ and by
$\norm{\nabla h_t}_\infty d_g(x,y)$ when $d_g(x,y)<r$. This gives
\[
  [h_t]_{C^\gamma}\leq C_\sigma t^\beta r^{\alpha-\gamma}
  =C_\sigma t^{\beta-\frac{(\beta+b)(\gamma-\alpha)}{2-\alpha}}.
\]
The exponent is positive if $\gamma<\frac{2\beta+\alpha b}{\beta+b}$.
At $b=np^*-1$, this upper bound exceeds $\gamma_*$ precisely when
$\beta>1-\frac{\alpha}{\gamma_*}$, since $np^*\gamma_*=2$.
Thus we can choose $\sigma>0$ small and then $\gamma$ with
\[
  \gamma_*<\gamma<\min\left\{1,\frac{2\beta+\alpha b}{\beta+b}\right\}.
\]
Summing over dyadic times as in \eqref{eq:dyadic-decomposition} gives a
uniform $C^\gamma$ bound for $\varphi$. By the smooth approximation used
in the proof of Theorem~\ref{thm:main}, this bound extends to all $L^p$
densities. This contradicts the spatial upper bound recalled in the
introduction~\cite[p.~621]{DD+}.
\end{proof}

\section*{Use of AI}
While reading the paper by Li, Wang and Zheng~\cite{LWZ}, we had the idea
of using the twisted Kähler--Ricci flow to regularize the potential.
ChatGPT assisted with details of the proofs and their presentation.

\end{document}